\documentclass[12pt,reqno]{amsart}
\usepackage{amscd}
\usepackage{amsfonts}
\usepackage{bbm}
\usepackage{times}
\usepackage{amssymb}
\usepackage{mathrsfs}
\usepackage{xcolor}
\usepackage[normalem]{ulem}  
\usepackage{tabularx}
\usepackage{amsthm}
\usepackage{amsmath}
\usepackage[hypertexnames=false,colorlinks,linkcolor=blue,anchorcolor=blue,citecolor=blue]{hyperref}
\usepackage{tikz}
\usepackage{ifthen} 
\usepackage{enumerate}
\theoremstyle{plain}
\makeatletter

\newcommand{\Rmnum}[1]{\expandafter\@slowromancap\romannumeral #1@}
\makeatother

\newtheorem{theorem}{Theorem}[section]
\newtheorem{lemma}[theorem]{Lemma}
\newtheorem{proposition}[theorem]{Proposition}
\newtheorem{corollary}[theorem]{Corollary}

\newcommand{\D}{\mathbb{D}}
\newcommand{\T}{\mathbb{T}}
\newcommand{\B}{\mathcal{B}}
\newcommand{\F}{\mathcal{F}}
\newcommand{\J}{\mathcal{J}}
\newcommand{\Q}{\mathcal{Q}}
\newcommand{\dist}{\operatorname{dist}}
\newcounter{alphabet}


\def \Q{\mathcal Q}

\def \R{\mathbb{R}}

\begin{document}
\title[Endpoint superposition operators on $\Q_s$ spaces]{Superposition operators from $\Q_s$ into Dirichlet-type spaces: the endpoint case}

\author{Songxiao Li}
\address{\hspace*{-\parindent}Songxiao Li: Department of Mathematics, Shantou University,  Shantou 515063, Guangdong, P. R. China}
\email{jyulsx@163.com}

\author{Fangmei Sun}
\address{\hspace*{-\parindent}Fangmei Sun: School of Mathematics and Systems Science,  Guangdong Polytechnic Normal University,  Guangzhou, 510665, Guangdong, P. R. China}
\email{fmsun@gpnu.edu.cn}

\author{Hasi Wulan}
\address{\hspace*{-\parindent}Hasi Wulan: Department of Mathematics, Shantou University,  Shantou 515063, Guangdong, P. R. China}
\email{wulan@stu.edu.cn}

\subjclass[2020]{30H25, 30J10, 47H30}
\renewcommand{\subjclassname}{2020 Mathematics Subject Classification}
\keywords{Superposition operator, $\Q_s$ space, Dirichlet-type space, Carleson measure, weighted Bergman projection.}

\begin{abstract}
Let $0<s<1$ and $2\leq p<\infty$. At the endpoint $\alpha=p-2+s$, we prove that an entire function $\varphi$ induces a superposition operator from $\Q_s$ into the Dirichlet-type space $\mathcal D_{\alpha}^p$ if and only if $\varphi$ is affine. This endpoint behavior differs from that in the non-endpoint cases. The same characterization holds when $\Q_s$ is replaced by the $\Q_s$-norm closure of the polynomials.
For each $0<s<1$, we construct a function $F_s$ in this closure such that
$$F_s^2\notin\mathcal D_{p-2+s}^p$$
for every $2\leq p<\infty$. 
The quadratic symbol $w\mapsto w^2$ disproves the endpoint conjecture of Sun and Wulan. This characterization also resolves the endpoint case left open by Galanopoulos, Girela and Márquez.
\end{abstract}

\maketitle

\vskip 8mm
\section{Introduction} 

Let $\D$ be the unit disc, let $dA$ be normalized area measure, and let $H(\D)$ be the space of holomorphic functions on $\D$.
  For $0<p<\infty$ and $\alpha>-1$, the space $\mathcal D^p_\alpha$ consists of the functions $f\in H(\D)$ for which
$$\|f\|_{\mathcal{D}^p_\alpha}^{p}=|f(0)|^{p}+\int_{\D}|f'(z)|^{p}(1-|z|^{2})^{\alpha}dA(z)<\infty.$$
For $0\leq s<\infty$, the conformally invariant space $\Q_s$ consists of the functions $f\in H(\D)$ satisfying
$$\sup_{a\in\D}\int_{\D}|f'(z)|^{2}\bigl(1-|\sigma_a(z)|^{2}\bigr)^{s}dA(z)<\infty, \quad \sigma_a(z)=\frac{a-z}{1-\overline a z}.$$
We equip $\Q_s$ with the norm
$$\|f\|_{\Q_s}=\left(|f(0)|^{2}+\sup_{a\in\D}\int_{\D}|f'(z)|^{2}\bigl(1-|\sigma_a(z)|^{2}\bigr)^{s}dA(z)\right)^{\frac12}.$$
Denote by $\Q_{s,0}$ the closure of the analytic polynomials in the $\Q_s$ norm.
For background on $\Q_s$ spaces, see \cite{Xiao0, Xiao}.
 
An entire function $\varphi$ defines a superposition operator by
$$S_\varphi(f)=\varphi\circ f,\quad f\in H(\D).$$
We study which entire symbols $\varphi$ send every function in $\Q_s$, or even in $\Q_{s,0}$, into the endpoint Dirichlet-type space $\mathcal D^p_{p-2+s}$.

Superposition operators between Bergman, Bloch, Dirichlet-type and $\Q_s$ spaces have been studied in \cite{AMV,BFV,CG,Xiong}.
For $0<s<1$ and $2\le p<\infty$, Galanopoulos, Girela and M\'arquez \cite{GGM} characterized the entire functions $\varphi$ satisfying $S_\varphi(\Q_s)\subset\mathcal D^p_\alpha$, except in the range
$$p-2<\alpha<p-1,\quad \frac{(s+1)p}{2}-1\le\alpha\le p-2+s.$$
See also \cite[Theorems A and B]{SW}. Sun and Wulan~\cite[Theorem~1.1]{SW} handled the part of this range given by
$$0<s<1,\quad 2<p<\infty,\quad p-2<\alpha<p-1,\quad \frac{(s+1)p}{2}-1\le\alpha<p-2+s.$$
They showed that, for these parameters, the constant symbols are exactly those with  $S_\varphi(\Q_s)\subset\mathcal D^p_\alpha.$ This leaves the endpoint $\alpha=p-2+s$. 

For a nonconstant entire function $\varphi$, write $M(r,\varphi)$ for its maximum modulus on the circle of radius $r$ and $\rho(\varphi)$ for its order. Thus
$$M(r,\varphi)=\max_{|z|=r}|\varphi(z)|,\quad \rho(\varphi)=\limsup_{r\to\infty} \frac{\log\log M(r,\varphi)}{\log r}.$$
For convenience, we set $\rho(\varphi)=0$ when $\varphi$ is constant. 
For $0<\rho(\varphi)<\infty$, define the type by
$$\tau(\varphi)=\limsup_{r\to\infty}\frac{\log M(r,\varphi)}{r^{\rho(\varphi)}}.$$

The above known results are illustrated in Figure~\ref{fig:parameter-region}, where the red dashed line and the point $(2,s)$ represent the remaining endpoint cases.

\begin{figure}[htbp]
\centering
\resizebox{0.47\textwidth}{!}{
\begin{tikzpicture}[scale=1.2, line cap=round, line join=round]

\def\s{0.25}
\def\xmax{5}
\def\ymax{3.25}

\fill[gray!35] (0,-1) rectangle (\xmax,\ymax);
\fill[gray!65]
  (0,-1) -- (2,\s) -- (\xmax,\ymax) -- (\xmax,-1) -- cycle;

\draw[dashed, thick] (0,-1.2) -- (0,\ymax);
\draw[dashed, thick] (0,-1) -- (\xmax,-1);

\draw[->, thick] (-0.5,0) -- (\xmax+0.2,0)
  node[right] {$p$};
\draw[->, thick] (0,0) -- (0,\ymax+0.15)
  node[left] {$\alpha$};

\draw[thick] (0,-1) -- (2,\s);
\draw[red, dashed, thick] (2,\s) -- (\xmax,\ymax);

\foreach \x in {1,2,3}
  \draw[thick] (\x,0) -- (\x,0.1)
    node[below=4pt] {$\x$};

\foreach \y in {1,2,3}
  \draw[thick] (0,\y) -- (0.1,\y)
    node[left=5pt] {$\y$};

\draw[thick] (0,\s) -- (0.1,\s)
  node[left=5pt] {$s$};

\node[below left] at (0,0) {$0$};
\node[left] at (0,-1) {$-1$};

\filldraw[fill=white, draw=black, thick] (0,-1) circle (2.5pt);
\filldraw[fill=white, draw=black, thick] (2,\s) circle (2.5pt);
\node[above left] at (2,\s) {$(2,s)$};

\node[
  anchor=north west,
  align=left,
  font=\footnotesize,
  text width=4.4cm
] at (0.2,3.0)
  {$\varphi$ is of order less than one,\\
   or of order one and type zero};

\node[font=\footnotesize] at (3.6,0.6)
  {$\varphi$ is constant};

\end{tikzpicture}
}
\caption{\(0<s<1\)}
\label{fig:parameter-region}
\end{figure}

Let $0<s<1$ and $2\leq p<\infty$. Sun and Wulan~\cite[p.~3433]{SW} conjectured that
\begin{equation}\label{eq:inclusion}
S_\varphi(\Q_s)\subset\mathcal D^p_{p-2+s}
\end{equation}
holds exactly for entire functions $\varphi$ of order less than one, or of order one and type zero. 
Constant symbols naturally satisfy the inclusion; however, nonconstant symbols satisfying the inclusion require the growth restriction. 
To establish necessity, we note that since $p-2+s<p-1$, the target space in \eqref{eq:inclusion} embeds continuously into $\mathcal D^p_{p-1}$, to which \cite[Theorem~2(a)]{GGM} applies. 
Conversely, sufficiency fails in general. For the order-zero quadratic symbol $w\mapsto w^2$, one can construct a function that disproves sufficiency for all $p$ under consideration.

\begin{theorem}\label{thm:main}
Fix $s\in(0,1)$. There exists a function $F_s$ in $\Q_{s,0}$ such that
$$F_s^2\notin\mathcal D^p_{p-2+s}$$
for every $p\in[2,\infty)$.
\end{theorem}

Theorem~\ref{thm:main} shows that the square map already violates the conjectured inclusion on $\Q_{s}$. The test function depends only on $s$.

\begin{corollary}\label{cor:conjecture}
For each $0<s<1$ and $2\leq p<\infty$, the growth condition of Sun and Wulan fails to imply the inclusion \eqref{eq:inclusion}.
\end{corollary}

For the full endpoint classification, we show that a non-affine entire symbol cannot act by superposition even on $\Q_{s,0}$.

\begin{theorem}\label{thm:entire}
Fix $0<s<1$ and $2\leq p<\infty$, and let $\varphi$ be an entire function. The following statements are equivalent:
\begin{enumerate}
\item[\textup{(i)}] $S_\varphi(\Q_s)\subset\mathcal D^p_{p-2+s}$.
\item[\textup{(ii)}] $S_\varphi(\Q_{s,0})\subset\mathcal D^p_{p-2+s}$.
\item[\textup{(iii)}] $\varphi(w)=aw+b$ for some $a,b\in\mathbb C$.
\end{enumerate}
\end{theorem}

Combining Theorem~\ref{thm:entire} with the results of Galanopoulos, Girela and M\'arquez~\cite{GGM} and Sun and Wulan~\cite[Theorems A, B and 1.1]{SW}, we obtain the complete classification in the parameter range under consideration, which is summarized in Figure~\ref{fig:parameter-region-2}.  In particular, at the endpoint, order alone is insufficient: both symbols $w$ and $w^2$ have order zero, yet only the former satisfies the inclusion.

\begin{figure}[htbp]
\centering

\resizebox{0.47\textwidth}{!}{
\begin{tikzpicture}[scale=1.2, line cap=round, line join=round]

\def\s{0.25}
\def\xmax{5}
\def\ymax{3.25}

\fill[gray!35] (0,-1) rectangle (\xmax,\ymax);
\fill[gray!65]
  (0,-1) -- (2,\s) -- (\xmax,\ymax) -- (\xmax,-1) -- cycle;

\draw[dashed, thick] (0,-1.2) -- (0,\ymax);
\draw[dashed, thick] (0,-1) -- (\xmax,-1);

\draw[->, thick] (-0.5,0) -- (\xmax+0.2,0)
  node[right] {$p$};
\draw[->, thick] (0,0) -- (0,\ymax+0.15)
  node[left] {$\alpha$};

\draw[thick] (0,-1) -- (2,\s);
\draw[red, thick] (2,\s) -- (\xmax,\ymax);
\node[red, font=\footnotesize, rotate=45] at (3.2,1.7)
  {$\varphi$ is affine};

\foreach \x in {1,2,3}
  \draw[thick] (\x,0) -- (\x,0.1)
    node[below=4pt] {$\x$};

\foreach \y in {1,2,3}
  \draw[thick] (0,\y) -- (0.1,\y)
    node[left=5pt] {$\y$};

\draw[thick] (0,\s) -- (0.1,\s)
  node[left=5pt] {$s$};

\node[below left] at (0,0) {$0$};
\node[left] at (0,-1) {$-1$};

\filldraw[fill=white, draw=black, thick] (0,-1) circle (2.5pt);
\node[above left] at (2,\s) {$(2,s)$};

\node[
  anchor=north west,
  align=left,
  font=\footnotesize,
  text width=4.4cm
] at (0.2,3.0)
  {$\varphi$ is of order less than one,\\
   or of order one and type zero};

\node[font=\footnotesize] at (3.6,0.6)
  {$\varphi$ is constant};

\end{tikzpicture}
}
\caption{\(0<s<1\)}
\label{fig:parameter-region-2}
\end{figure}

Our construction builds on the Cantor-type geometry and the weighted Bergman projection method of Hu, Xiao and Zhou \cite[Sections~2-4]{HXZ}. Their test functions are finite sums with coefficients $\frac1n$, and their pointwise lower estimates are designed for a Carleson embedding problem. In our approach to the endpoint superposition problem, we establish simultaneous lower estimates for a function and its derivative on positive-area regions. To achieve this, we introduce a distinct square-summable coefficient sequence and refine the estimates for the contributions of ancestors, descendants, and arcs in other branches. The resulting infinite sum defines a function $F_s\in\Q_{s,0}$, independent of $p$. We then use the identity $(F_s^2)'=2F_sF_s'$ to convert the simultaneous lower bounds into divergence of the endpoint integral. To handle general entire symbols, we use the Baire category theorem to extract a local bound, and apply Cauchy's coefficient formula to isolate the quadratic term.

This paper is organized as follows. Section~\ref{sec:prelim} presents the analytic estimates and the Cantor family, along with the coefficient sequence needed for the construction. In Section~\ref{sec:proof}, we construct $F_s$, establish the simultaneous localization estimates, and prove Theorem~\ref{thm:main}.  The endpoint characterization of the entire symbols is proved in Section~\ref{sec:entire} .

For nonnegative $A$ and $B$, write $A\lesssim_s B$ when $A\le C_s B$ for some positive constant $C_s$ depending only on $s$. Write $A\gtrsim_s B$ when $B\lesssim_s A$, and $A\approx_s B$ when both bounds hold. An unsubscripted comparison uses a constant that is absolute or depends only on parameters fixed in the argument.

\section{Preliminaries and lemmas}
\label{sec:prelim}

Let  $\T=\partial\D$ and let $|I|$ denote the arc length of $I\subset\T$, normalized by $2\pi$. Throughout, arcs are assumed to have positive length, with  $I=\T$ allowed. For a proper arc $I$, the corresponding Carleson square is
$$S(I)=\{r\zeta:\zeta\in I,\ 1-|I|<r<1\}.$$
In particular, $S(\T)=\D$. 
A positive Borel measure $\mu$ on $\D$ is called an $s$-Carleson measure if
$$\sup_{I\subset\T}\frac{\mu(S(I))}{|I|^{s}}<\infty.$$
A holomorphic function $f$ belongs to $\Q_s$ if and only if the measure
$$|f'(z)|^2(1-|z|^2)^s\,dA(z)$$
is $s$-Carleson. Equivalently, the norm is given by
\begin{equation}\label{eq:carleson}
\|f\|_{\Q_s}^{2}\approx |f(0)|^{2}+\sup_{I\subset\T}\frac{1}{|I|^{s}} \int_{S(I)}|f'(z)|^{2}(1-|z|^{2})^{s} dA(z)
\end{equation}
from \cite[Theorem 1.1.3]{Xiao}. We also use the fact that $\Q_s$ embeds continuously into the Bloch space $\B$, equipped with the norm
$$\|f\|_{\B}=|f(0)|+\sup_{z\in\D}(1-|z|^{2})|f'(z)|.$$

For $s>-1$, let $T_s$ denote the Tent space of measurable functions $G$ for which
$$\|G\|^{2}_{T_s}=\sup_{I\subset\T}\frac{1}{|I|^{s}}\int_{S(I)}|G(w)|^{2}\,dA_s(w)$$
is finite. Here, $dA_s(w)=(s+1)(1-|w|^2)^s\,dA(w)$ is the normalized weighted area measure.
The term corresponding to $I=\T$ yields $\|G\|_{L^2(dA_s)}\leq\|G\|_{T_s}$. For $G\in T_s$, the weighted Bergman projection is
\begin{equation*}
B_sG(z)=\int_{\D}\frac{G(w)}{(1-z\overline w)^{2+s}}\,dA_s(w),
\end{equation*}
where the power is defined by the analytic logarithm on the right half-plane that is real on the positive axis.
Write $\mathcal I_sG$ for the primitive of $B_sG$ vanishing at the origin, that is,
$$\mathcal I_sG(z)=\int_{0}^{z}B_sG(\xi)\,d\xi, \quad z\in\D.$$
Given a scalar $c>0$ and an arc $I$, define $cI$ as the concentric arc with normalized length $\min\{c|I|,1\}$.

We use the tent-space estimate for the weighted Bergman projection from \cite[Lemma 2.2]{HZcomp}, with $dA_s$ normalized as above; the same bound is also given in \cite[Lemma 3.1]{HXZ}.

\begin{lemma}\label{lem:tent}
\textup{\cite{HXZ, HZcomp}}
Let $0<s<1$. There exists a constant $C_s>0$, such that
$$\|B_sG\|_{T_s}\le C_s\|G\|_{T_s}$$
for all $G\in T_s$. 
\end{lemma}

Since $\mathcal I_sG$ vanishes at the origin and $(\mathcal I_sG)'=B_sG$, a combination of \eqref{eq:carleson} and Lemma~\ref{lem:tent} gives
\begin{equation}\label{eq:primitive-Qs}
\|\mathcal I_sG\|_{\Q_s}\le C_s\|G\|_{T_s}.
\end{equation}

For a measurable set $E\subset \D$, write
$$A_s(E)=\int_{E}dA_s.$$
In particular, $A_0$ coincides with the normalized area measure $A$.
Given a measurable set $R\subset \D$ with $0<A_s(R)<\infty$, define
$$b_R=A_s(R)^{-\frac12}\mathbf{1}_{R}.$$
We apply (\ref{eq:primitive-Qs}) to sums of such indicator functions. The subsequent proposition generalizes the finite-sum estimate in \cite[Lemma 3.2]{HXZ} to a countable family of pairwise disjoint sets.

\begin{proposition}\label{prop:synthesis} 
Fix $0<s<1$. Let $\mathcal J$ be a countable family of arcs, and for each $J\in\mathcal J$, let $R_J\subset S(J)$ be a measurable
set. Suppose that the following conditions hold:
\begin{enumerate}
\item [(i)] The sets $\{R_J\}_{J\in\mathcal J}$ are pairwise disjoint and satisfy $0<A_s(R_J)<\infty$ for each $J\in\mathcal J$.

\item [(ii)] There exists a constant $C_0\geq1$ such that, for every $J\in\mathcal J$ and every arc $K\subset\mathbb T$, if  $R_J\cap S(K)\ne\emptyset$, then 
$$J\subset C_0K.$$
\item [(iii)] The nonnegative $d_J$ satisfy
\begin{equation}\label{eq:carleson-d}
\sup_{K\subset\mathbb T}\frac1{|K|^s}\sum_{\substack{J\in\mathcal J\\J\subset K}}d_J=\Lambda<\infty.
\end{equation}
\end{enumerate}

For each $J\in\mathcal J$, choose a complex number $\omega_J$ with $|\omega_J|=1$. Then the series
$$G=\sum_{J\in\mathcal J}\omega_Jd_J^{\frac12}b_{R_J}$$
converges in $L^2(dA_s)$. Moreover, $\mathcal I_sG\in \Q_s$ and
$$\|\mathcal I_sG\|_{\Q_s}\leq C_{s,C_0}\Lambda^{\frac12}.$$
\end{proposition}

\begin{proof}
Taking $K=\mathbb T$ in \eqref{eq:carleson-d}, we obtain
$$\sum_{J\in\mathcal J}d_J\leq\Lambda<\infty.$$
Since the sets $R_J$ are pairwise disjoint and $\|b_{R_J}\|_{L^2(dA_s)}=1$, for every finite subset $\mathcal E\subset\mathcal J$, we have
$$\left\|\sum_{J\in\mathcal E}\omega_Jd_J^{\frac12}b_{R_J}\right\|_{L^2(dA_s)}^2=\sum_{J\in\mathcal E}d_J.$$
Consequently, the finite partial sums of the series defining $G$ form a Cauchy net in $L^2(dA_s)$. Thus, the series defining $G$ converges in $L^2(dA_s)$.

For a fixed arc $K$, only those indices $J$ for which $R_J\cap S(K)\ne\emptyset$ yield nonzero terms in the integral over $S(K)$. By condition (ii), each such $J$ satisfies $J\subset C_0K$, and hence
\begin{align*}
\int_{S(K)}|G|^2 dA_s &\leq \sum_{\substack{J\in\mathcal J\\R_J\cap S(K)\ne\emptyset}}d_J \leq \sum_{\substack{J\in\mathcal J\\J\subset C_0K}}d_J \leq\Lambda|C_0K|^s \leq C_0^s\Lambda|K|^s.
\end{align*}
Taking the supremum over $K$ after dividing by $|K|^s$ gives $\|G\|_{T_s}^2\leq C_0^s\Lambda$. The estimate for $\mathcal I_sG$ now follows from \eqref{eq:primitive-Qs}.
\end{proof}

We employ the Cantor construction from  \cite[Section 2.1]{HXZ}. Begin with an arc $I_0\subset\T$ of normalized length $\ell_0=\frac12$. Choose integers $L,M\ge100$ and set
$$R=M^{\frac1s}.$$
For each parent arc $I$, we select $M$ children, each of length $\frac{|I|}{R}$. The integer $L$ controls the separation between children, measured in units of their common length. We first fix $L$ sufficiently large, and then choose $M$ large enough such that
\begin{equation}\label{eq:LM}
(L+10)\frac{M}{R}<10^{-4}.
\end{equation}

The families $\{\mathcal F_n\}_{n\ge0}$ are constructed by induction. Set
$$\mathcal F_0=\{I_0\}.$$
Suppose that $\mathcal F_n$ has been constructed. For each $I\in\mathcal F_n$, select $M$ pairwise disjoint subarcs
$$I_1,\ldots,I_M\subset I,$$
listed in their order along $I$, with the following properties:
\begin{enumerate}
\item [(i)] Each child has length
$$|I_a|=\frac{|I|}{R}, \quad 1\leq a\leq M.$$
\item [(ii)] All the children lie in the central subarc of $I$ of length $10^{-4}|I|$.
\item [(iii)] The children satisfy
$$\operatorname{dist}(I_a,I_b)\geq |a-b|L\frac{|I|}{R}, \quad 1\leq a<b\leq M,$$
where $\operatorname{dist}$ denotes the normalized arclength distance on $\T$.
\end{enumerate}

By \eqref{eq:LM}, such a selection is possible. In fact, if we arrange the $M$ children in order and leave a gap of length $\frac{L|I|}{R}$ between each pair of consecutive children, the total length required is
$$M\frac{|I|}{R}+(M-1)L\frac{|I|}{R}=\frac{M+(M-1)L}{R}|I|\leq\frac{(L+1)M}{R}|I|<10^{-4}|I|.$$
Thus the children fit within the prescribed central subarc. Since the central subarc has normalized length less than $\frac12$, the distance between any two of its points equals their arclength distance along this subarc. Moreover, for $a<b$, there are $b-a$ such gaps between $I_a$ and $I_b$, so the separation condition holds.

Let $\mathcal F_{n+1}$ be the collection of all children of the arcs in $\mathcal F_n$, so that each arc in $\mathcal F_{n+1}$ has a unique parent in $\mathcal F_n$. The length of any arc in $\mathcal F_n$ is
$$\ell_n=\ell_0R^{-n},$$
and the cardinality of  $\mathcal F_n$ is 
$$\#\mathcal F_n=M^n.$$
Since $R^s=M$, we obtain
\begin{equation}\label{eq:mass}
\sum_{I\in\F_n}|I|^{s}=M^{n}\ell_n^{s}=\ell_0^{s}.
\end{equation}

To control the mass inside a single arc, we use  the estimate from \cite[Lemma 2.2]{HXZ}, which bounds the sum of the $s$-th powers of the lengths of all level-$n$ arcs lying wholly inside $K$.

\begin{lemma}\label{lem:packing}
Let $0<s<1$. For any arc $K\subset\mathbb T$ and any integer $n\geq0$,
$$\sum_{\substack{I\in\mathcal F_n\\I\subset K}}|I|^s\leq \left(2+\frac{R}{L}\right)|K|^s.$$
\end{lemma}

For $n\geq 2$, define
\begin{equation}\label{eq:sequence}
a_n=\frac{1}{\sqrt{n}\log(n+1)},\quad A_n=\sum_{k=2}^{n}a_k.
\end{equation}
By comparison and the integral test, 
\begin{equation}\label{eq:ell2}
\sum_{n=2}^{\infty}a_n^{2}<\infty\quad \text{and}\quad A_n\to\infty~~\text{as}~~n\to\infty.
\end{equation}
The function $F_s$ in Section~\ref{sec:proof} is constructed using the sequence $a_n$. The square summability of $a_n$ controls  the $\Q_s$ norm of $F_s$. To ensure the Dirichlet-type integral of $F_s^2$ diverges, we also require the series $\sum_{n=2}^{\infty}(A_na_n)^p$ to diverge for every finite $p\geq 2$. The following lemma establishes several properties, including a lower bound for $A_na_n$ that guarantees this divergence.

\begin{lemma}\label{lem:sequence}
Let $\{a_n\}$ and $\{A_n\}$ be the sequences defined by \eqref{eq:sequence}. Then for all $n\geq 4$,
\begin{equation}\label{eq:Aanan}
A_na_n\geq\frac{3}{4\log^{2}(n+1)}.
\end{equation}
Moreover, for all integers $n\geq3$ and $R>2$, 
$$\sum_{k=2}^{n-1}a_kR^{-(n-k)}\leq\frac{2}{R-2}a_n$$
and
\begin{equation*}
\sum_{k=n+1}^{\infty}a_kR^{-(k-n)}\leq\frac1{R-1}a_n.
\end{equation*}
\end{lemma}

\begin{proof}
For $n\geq4$, since $\{a_n\}_{n\geq2}$ is decreasing, we obtain
$$A_na_n\geq(n-1)a_n^2 =\frac{n-1}{n\log^2(n+1)}\geq\frac3{4\log^2(n+1)}.$$

Given $n\geq3$, the definition of $a_n$ gives
$$\frac{a_{n-1}}{a_n}=\sqrt{\frac n{n-1}} \frac{\log(n+1)}{\log n}\leq \frac43\sqrt{\frac32}<2.$$
Consequently, for any $2\le k<n$, it follows that
$$a_k=a_n\prod_{j=k+1}^{n}\frac{a_{j-1}}{a_j}\leq 2^{n-k}a_n.$$
Therefore, for $R>2$, we deduce
$$\sum_{k=2}^{n-1}a_kR^{-(n-k)}\leq a_n\sum_{j=1}^{\infty}\left(\frac2R\right)^j=\frac{2}{R-2}a_n.$$

Applying the monotonicity of $\{a_n\}$ again, for $k>n$ and $R>2$, we have
$$\sum_{k=n+1}^{\infty}a_kR^{-(k-n)}\leq a_n\sum_{j=1}^{\infty}R^{-j}=\frac1{R-1}a_n.$$
This completes the proof of the lemma.
\end{proof}
\medskip

\section{Proof of the main results}
\label{sec:proof}

Let $0<s<1$. We construct $F_s$ by summing contributions from a Cantor family of arcs and show that polynomials approximate $F_s$ in the $\Q_s$ norm. Near each sufficiently small arc, we find a region on which both $|F_s|$ and $|F'_s|$ admit lower bounds. The regions are disjoint, so we can add their contributions to the Dirichlet-type integral of $F^2_s$.

\subsection[Construction and approximation]{Construction and approximation of \texorpdfstring{$F_s$}{Fs}}
Let $L$ and $M$ satisfy the conditions of Section~\ref{sec:prelim}, and let $\{a_n\}_{n\ge2}$ be the sequence defined there. 
The corresponding Cantor family is given by
$$\mathcal F=\bigcup_{n\geq2}\mathcal F_n. $$
Additional constraints on $L$ and $M$ will be specified in Section~\ref{subsec:localization}, with $L$ chosen before $M$.

For each $J\in\mathcal F$, let $\zeta_J$ denote the center of $J$. Following \cite[Section 3.1]{HXZ}, we use the region
\begin{equation*}
R_J=\left\{\rho\zeta: \zeta\in\T, \frac{5|J|}{8}\le 1-\rho\le\frac{3|J|}{4},\ \dist(\zeta,\zeta_J)\le 10^{-5}|J|\right\}.
\end{equation*}
Since the arcs in $\mathcal F_n$ are pairwise disjoint, $R_J\subset S(J)$, and the radial intervals at distinct levels are disjoint due to the inequality $\frac34\ell_{n+1}<\frac58\ell_n$, it follows that the family $\{R_J\}_{J\in\mathcal F}$ is pairwise disjoint. 
Their angular widths and radial heights are proportional to $|J|$, while $1-|w|^2\approx |J|$ throughout $R_J$. Consequently,
\begin{equation}\label{eq:AsRJ}
A_s(R_J)\approx_{s}|J|^{s+2}.
\end{equation}

For $n\geq2$ and $J\in\mathcal F_n$, set
$$d_J=a_n^2|J|^s, \quad \omega_J=\overline{\zeta_J}.$$
By Lemma \ref{lem:packing} and \eqref{eq:ell2}, we obtain the following estimate for every arc $K\subset\mathbb T$, 
\begin{align*}
\sum_{\substack{J\in\mathcal F\\J\subset K}}d_J = \sum_{n=2}^{\infty}a_n^2\sum_{\substack{J\in\mathcal F_n\\J\subset K}}|J|^s \leq
\left(2+\frac RL\right)|K|^s\sum_{n=2}^{\infty}a_n^2.
\end{align*}
Thus, $\{d_J\}_{J\in\mathcal F}$ satisfy condition (iii) in Proposition \ref{prop:synthesis}.
We next verify condition (ii). If $R_J\cap S(K)\ne\emptyset$, choose $w=\rho\zeta\in R_J\cap S(K)$. Then
$$\frac58|J|\le1-\rho<|K|$$
yielding $|J|<\frac85|K|$. Moreover, $\zeta\in K$ and $\operatorname{dist}(\zeta,\zeta_J)\le10^{-5}|J|$. 
If $4|K|\geq1$, then $J\subset4K=\mathbb T$ by convention. Suppose now that $4|K|<1$. For every $\xi\in J$, the triangle inequality gives
\begin{align*}
\operatorname{dist}(\xi,\zeta_K) 
&\leq \operatorname{dist}(\xi,\zeta_J)+\operatorname{dist}(\zeta_J,\zeta)+\operatorname{dist}(\zeta,\zeta_K)\\
&\leq \left(\frac12+10^{-5}\right)|J|+\frac{|K|}{2}\\
& <2|K|.
\end{align*}
As a result, $J\subset4K$. Hence condition (ii) of Proposition \ref{prop:synthesis} holds with $C_0=4$.

Since $|\omega_J|=1$, Proposition \ref{prop:synthesis} now applies to show that the series
$$G_s=\sum_{n=2}^{\infty}\sum_{J\in\F_n}a_n\overline{\zeta_J}\,|J|^{\frac s2}b_{R_J}$$
converges in \(L^2(dA_s)\), and that
\begin{equation}\label{eq:GF}
F_s:=\mathcal I_sG_s\in \Q_s.
\end{equation}
The phase factors $\overline{\zeta_J}$ ensure positivity of the real parts of the main terms in Section~\ref{subsec:localization}, after a suitable rotation in the estimate for $F_s'$. We first establish a key approximation result for $F_s$.

\begin{proposition}\label{prop:Qs}
Let $0<s<1$. The function $F_s$ defined in \eqref{eq:GF} belongs to $\Q_{s,0}$. 
\end{proposition}

\begin{proof}
For $N\geq2$, set
$$G_s^{(N)}=\sum_{n=2}^{N}\sum_{J\in\F_n}a_n\overline{\zeta_J}|J|^{\frac s2}b_{R_J},
\qquad F_s^{(N)}=\mathcal I_sG_s^{(N)}.$$
Applying the synthesis estimate to the tail as before yields
$$\|G_s-G_s^{(N)}\|_{T_s}^2
\leq4^s\left(2+\frac RL\right)\sum_{n=N+1}^\infty a_n^2.$$
By \eqref{eq:primitive-Qs} and \eqref{eq:ell2}, it follows that
$$\|F_s-F_s^{(N)}\|_{\Q_s}
\lesssim_{s,L,M}\left(\sum_{n=N+1}^\infty a_n^2\right)^{\frac12}\longrightarrow0.$$
Furthermore, the continuous embedding $\Q_s\subset\mathcal B$ also implies locally uniform convergence of $F_s^{(N)}$ and $(F_s^{(N)})'$ to $F_s$ and $F_s'$, respectively.

For fixed $N$, the support of $G_s^{(N)}$ lies in $\{|w|\leq1-\frac58\ell_N\}$. The integral defining $B_sG_s^{(N)}$ therefore extends holomorphically to the disc of radius $(1-\frac58\ell_N)^{-1}>1$, as does its primitive $F_s^{(N)}$. The Taylor polynomials of $F_s^{(N)}$, together with their derivatives, converge uniformly on $\overline{\D}$. Since for any function $h$ holomorphic on a neighborhood of $\overline{\D}$,
$$\|h\|_{\Q_s}^2\leq |h(0)|^2+\sup_{z\in\D}|h'(z)|^2,$$
these polynomials converge in the $\Q_s$ norm. Thus $F_s^{(N)}\in\Q_{s,0}$ for all $N$. The closedness of $\Q_{s,0}$ and convergence in $\Q_s$ now yield $F_s\in\Q_{s,0}$.
\end{proof}
 
\subsection[Geometry of the localization regions]{Geometry of the regions \texorpdfstring{$E_I$}{EI}}

The regions $R_J$ were used in the construction of $G_s$. A second family of regions is now introduced to establish simultaneous lower bounds for $F_s$ and $F_s'$.
For each $I\in\F_n$, take the region
\begin{equation}\label{eq:EI}
E_I=\left\{r\zeta: \zeta\in\T, \frac{7|I|}{16}\le 1-r\leq\frac{9|I|}{16},\ \dist(\zeta,\zeta_I)\leq 10^{-5}|I|\right\}.
\end{equation}
The regions in the family $\{E_I\}_{I\in\mathcal F}$ are pairwise disjoint. Indeed, within any fixed level, the angular coordinates of these regions lie in the corresponding arcs, which are pairwise disjoint. Across different levels, the radial-depth intervals are disjoint since
$$\frac{9}{16}\ell_{n+1}<\frac{7}{16}\ell_n.$$

\begin{lemma}\label{lem:geometry}
The following statements hold.
\begin{enumerate}
\item[(i)] Let $\xi,\zeta\in\mathbb T$. For points $z=r\xi$ and $w=\rho\zeta$ in $\D$, there exist absolute constants $c,C>0$ such that
\begin{align*}
c\bigl[(1-r)+(1-\rho)+\dist(\xi,\zeta)\bigr] \leq |1-z\overline{w}| \nonumber\leq C\bigl[(1-r)+(1-\rho)+\dist(\xi,\zeta)\bigr].
\end{align*}
\item[(ii)] Let $n\geq2$, $I\in\mathcal F_n$, and let $k$ be an integer with $2\leq k\leq n$. Denote by $I^{(k)}$ the unique ancestor of $I$ at level $k$, with $I^{(n)}=I$. Then
\begin{equation*}
\dist(\zeta_I,\zeta_{I^{(k)}})<2\cdot 10^{-4}\ell_k.
\end{equation*}
\item[(iii)] Let $n,k\geq 2$, $I\in\mathcal F_n$ and $J\in\mathcal F_k$. Suppose neither $I$ nor $J$ contains the
other. Let $0\leq h<\min\{n,k\}$ be the level of their last common ancestor. If the two children at level $h+1$ containing $I$ and $J$, respectively, have indices that differ by $q$ in absolute value, then for every $z=r\xi\in E_I$,
$$\operatorname{dist}(\xi,J) \geq \frac{qL}{2}\ell_{h+1}.$$
\end{enumerate}
\end{lemma}

\begin{proof}
(i) For $\theta\in[-\pi,\pi]$ defined by $\xi\overline{\zeta}=e^{i\theta}$, we have 
$$\operatorname{dist}(\xi,\zeta)=\frac{|\theta|}{2\pi}.$$
Moreover,
$|1-z\overline w|^2
=(1-r\rho)^2+2r\rho(1-\cos\theta).$
Since $0\leq r,\rho<1$, it follows that
$$\frac{(1-r)+(1-\rho)}{2} \leq 1-r\rho \leq (1-r)+(1-\rho).$$
Also, for $|\theta|\leq\pi$,
$$\frac{2\theta^2}{\pi^2}\leq 1-\cos\theta\leq \frac{\theta^2}{2}.$$

First suppose that $r\rho\ge \frac14$. The above estimates give
$$|1-z\overline w|^2\approx \bigl[(1-r)+(1-\rho)\bigr]^2+\theta^2.$$
Taking square roots gives
$$|1-z\overline w| \approx (1-r)+(1-\rho)+\operatorname{dist}(\xi,\zeta).$$
Next, suppose that \(r\rho<\frac14\). In this case,
$$\frac34<1-r\rho \leq |1-z\overline w| \leq 1+r\rho<\frac54.$$
Simultaneously, it holds that
$$\frac34<(1-r)+(1-\rho)\leq (1-r)+(1-\rho)+\operatorname{dist}(\xi,\zeta)\leq \frac52.$$
Thus, the same comparability remains valid in this case.  Since all constants involved are absolute, (i) is proved.

(ii) By construction, each child lies in the central subarc of its parent, whose length is $10^{-4}$ times that of the parent. 
Hence, the centers of a parent and its child at levels $j$ and $j+1$, respectively, satisfy
$$\operatorname{dist} \bigl(\zeta_{I^{(j+1)}},\zeta_{I^{(j)}}\bigr) \leq 10^{-4}\ell_j.$$
Applying the triangle inequality along the ancestral chain yields
\begin{align*}
\operatorname{dist}\bigl(\zeta_I,\zeta_{I^{(k)}}\bigr)
&\leq
\sum_{j=k}^{n-1}
\operatorname{dist}
  \bigl(\zeta_{I^{(j+1)}},\zeta_{I^{(j)}}\bigr)\\
&\leq 10^{-4}\sum_{j=k}^{n-1}\ell_j\\
&\leq 10^{-4}\ell_k\sum_{m=0}^{\infty}R^{-m}\\
&=\frac{10^{-4}}{1-R^{-1}}\ell_k\\
&<2\cdot10^{-4}\ell_k.
\end{align*}
The last inequality follows from $R>M>2$. When $k=n$, the sum is empty and the left-hand side distance is zero. This completes the proof of (ii).

(iii) Let $I$ and $J$ be as in the statement. Their ancestors at level $h+1$ are distinct children of their last common ancestor. Since their indices differ by $q$ in absolute value, the construction gives
$$\operatorname{dist}\bigl(I^{(h+1)},J^{(h+1)}\bigr) \geq qL\ell_{h+1}.$$
Here, $q\geq 1$. Since $\zeta_I\in I\subset I^{(h+1)}$ and $J\subset J^{(h+1)}$, we have
$$\operatorname{dist}(\zeta_I,J)\geq qL\ell_{h+1}.$$
For $z=r\xi\in E_I$, the definition of $E_I$ yields
$$\operatorname{dist}(\xi,\zeta_I)\le 10^{-5}|I|=10^{-5}\ell_n.$$
Consequently, the triangle inequality gives
\begin{align*}
\operatorname{dist}(\xi,J)
&\geq \operatorname{dist}(\zeta_I,J)
     -\operatorname{dist}(\xi,\zeta_I)\\
&\geq qL\ell_{h+1}-10^{-5}\ell_n\\
&\geq (qL-10^{-5})\ell_{h+1}\\
&\geq \frac{qL}{2}\ell_{h+1}.
\end{align*}
The third line uses $n\ge h+1$, while the last follows from $q\geq 1$ and $L\geq100$. 
\end{proof}

\subsection[Simultaneous localization]{Simultaneous localization of \texorpdfstring{$F_s$}{Fs} and \texorpdfstring{$F_s'$}{Fs derivative}}\label{subsec:localization}

For each $J\in\F$, define
$$U_{s,J}(z)=\overline{\zeta_J} |J|^{\frac s2}A_s(R_J)^{-\frac12}\int_{R_J}\frac{dA_s(w)}{(1-z\overline w)^{2+s}}.$$
To express its primitive, set
$$H_{s,J}(z)=\overline{\zeta_J} |J|^{\frac s2}A_s(R_J)^{-\frac12}\frac{1}{1+s}\int_{R_J}\frac{dA_s(w)}{\overline w(1-z\bar w)^{1+s}}$$
and 
$$C_{s,J}=\overline{\zeta_J} |J|^{\frac s2}A_s(R_J)^{-\frac12}\frac{1}{1+s}\int_{R_J}\frac{dA_s(w)}{\overline w}.$$
Then the function $H_{s,J}-C_{s,J}$ is the primitive of $U_{s,J}$ that vanishes at the origin. Indeed, 
$$\int_0^z\frac{d\xi}{(1-\xi\overline w)^{2+s}}=\left[\frac{(1-\xi\overline w)^{-(1+s)}}{(1+s)\overline w}\right]^{\xi=z}_{\xi=0}
=\frac{(1-z\overline w)^{-(1+s)}-1}{(1+s)\overline w}.$$
Applying this formula to $F_s^{(N)}$ and using the locally uniform convergence of $F_s^{(N)}$ and $(F_s^{(N)})'$ established in Proposition~\ref{prop:Qs}, we obtain
\begin{equation}\label{eq:atomic-series}
F_s'(z)=\sum_{k=2}^{\infty}a_k\sum_{J\in\F_k}U_{s,J}(z) \quad\text{and}\quad F_s(z)=\sum_{k=2}^{\infty}a_k\sum_{J\in\F_k}\bigl(H_{s,J}(z)-C_{s,J}\bigr).
\end{equation}

For the lower bound of $|F_s|$ on $E_I$, we adapt the argument in \cite[Theorem 4.1]{HXZ} and retain the term indexed by $I$ and its ancestors. For $|F_s'|$, the term indexed by $I$ alone will suffice. All remaining terms are estimated in absolute value.
In the proof of Proposition~\ref{prop:localization}, $C_s$ denotes a positive upper-bound constant depending only on $s$, which may change from line to line. We use a fixed positive constant $b_s$ for the lower bounds of the main terms. Both are independent of $L$, $M$, the levels, and the arcs. Recall that
$$L\geq100,\quad R=M^{\frac1s}>2,\quad M=R^s,\quad \ell_k=\ell_0R^{-k}.$$

\begin{proposition}\label{prop:localization}
Let $0<s<1$. The parameters $L$ and $M$ can be chosen in that order such that, for some constant $c_s>0$ and some integer $n_s\ge2$, the bounds
\begin{equation}\label{eq:lower}
|F_s(z)|\geq c_s A_n \quad \text{and}\quad |F_s'(z)|\geq c_s\frac{a_n}{\ell_n}
\end{equation}
hold throughout $E_I$ whenever $n\ge n_s$ and $I\in\F_n$.
\end{proposition}

\begin{proof}
Fixing an arc $I\in\mathcal F_n$, we separate the contributions from ancestors, incomparable arcs and descendants, and then organize the resulting sums according to the level $k$.

\noindent\textbf{Kernel estimates for individual atoms.}\quad For $z=r\xi\in\D$ and $w=\rho\zeta\in R_J$, Lemma \ref{lem:geometry} combined with the radial depth of $R_J$ yields
$$|1-z\overline w|\geq c\left[(1-r)+|J|+\dist(\xi,J)\right],$$
where $c>0$ is an absolute constant. Upon substituting this bound into the integrals that define $U_{s,J}$ and $H_{s,J}$ and applying the area estimate \eqref{eq:AsRJ}, we obtain
\begin{equation}\label{eq:UJ-bound}
|U_{s,J}(z)|\leq\frac{C_s|J|^{s+1}}{\left[(1-r)+|J|+\dist(\xi,J)\right]^{s+2}},
\end{equation}
\begin{equation}\label{eq:HJ-bound}
|H_{s,J}(z)|\leq\frac{C_s|J|^{s+1}}{\left[(1-r)+|J|+\dist(\xi,J)\right]^{s+1}}.
\end{equation}
Since $|w|\geq\frac58$ throughout $R_J$, the factor $\frac{1}{\overline w}$ remains bounded in the integrals defining both $H_{s,J}$ and $C_{s,J}$. The same area estimate then gives
\begin{equation}\label{eq:CJ-bound}
|C_{s,J}|\le C_s|J|^{s+1}.
\end{equation}

\medskip
\noindent\textbf{Estimates for ancestors of $I$.}\quad Fix $n\geq2$, $I\in\mathcal F_n$, and $z=r\xi\in E_I$. For $2\le k\leq n$, let $I^{(k)}$ be the ancestor of $I$ at level $k$, with $I^{(n)}=I$.

We claim that for a fixed $b_s>0$ depending only on $s$,
\begin{equation}\label{eq:ancestor-H-lower}
\operatorname{Re}H_{s,I^{(k)}}(z)\geq b_s,\quad 2\leq k\leq n,
\end{equation}
and
\begin{equation}\label{eq:main-U-lower}
\operatorname{Re}\bigl(\zeta_IU_{s,I}(z)\bigr)\geq\frac{b_s}{\ell_n}.
\end{equation}

Represent $z=re^{it}$ and $w=\rho e^{iu}$, with the arguments chosen such that $|t-u|\leq\pi$. Here, $|t-u|=2\pi\operatorname{dist}(e^{it},e^{iu})$. Since
$$\operatorname{Re}(1-z\overline w)\geq1-r\rho \quad\text{and}\quad |\operatorname{Im}(1-z\overline w)|\leq |t-u|,$$
it follows that
\begin{equation}\label{eq:kernel-argument}
|\arg(1-z\overline w)| \leq \frac{|t-u|}{1-r\rho} \leq \frac{2|t-u|}{(1-r)+(1-\rho)}.
\end{equation}

Suppose that $w\in R_{I^{(k)}}$. Combining the definitions of $E_I$ and $R_{I^{(k)}}$ with Lemma \ref{lem:geometry} (ii), we deduce
\begin{align*}
\operatorname{dist}(e^{it},e^{iu})&\leq \operatorname{dist}(e^{it},\zeta_I) +\operatorname{dist}(\zeta_I,\zeta_{I^{(k)}})
+\operatorname{dist}(\zeta_{I^{(k)}},e^{iu})\\
&< 10^{-5}\ell_n+2.1\cdot10^{-4}\ell_k.
\end{align*}
Furthermore, $(1-r)+(1-\rho)\geq\frac58\ell_k.$ Since $\ell_n\leq\ell_k$, \eqref{eq:kernel-argument} implies
$$|\arg(1-z\overline w)|\leq 4\pi \frac85\bigl(10^{-5}+2.1\cdot10^{-4}\bigr)<5\cdot10^{-3}.$$
The angular width of $R_{I^{(k)}}$ further yields
$$\left|\arg\left(\frac{\overline{\zeta_{I^{(k)}}}}{\overline w}\right)\right|\leq 2\pi\cdot10^{-5}\ell_k.$$
Thus, for $0<s<1$,
\begin{align*}
\operatorname{Re}\left[\frac{\overline{\zeta_{I^{(k)}}}}{\overline w(1-z\overline w)^{1+s}}\right]
&= \cos\left(\arg \left(\frac{\overline{\zeta_{I^{(k)}}}}{\overline w(1-z\overline w)^{1+s}}\right)\right) \left|\frac{\overline{\zeta_{I^{(k)}}}}{\overline w(1-z\overline w)^{1+s}}\right|\\
&\geq \frac12\left|\frac{\overline{\zeta_{I^{(k)}}}}{\overline w(1-z\overline w)^{1+s}}\right|.
\end{align*}
By Lemma \ref{lem:geometry} (i) and the distance estimates above, we have
$$|1-z\overline w|\approx\ell_k, \quad w\in R_{I^{(k)}}.$$
Consequently,
$$\operatorname{Re}H_{s,I^{(k)}}(z)\gtrsim_s \frac{\ell_k^{\frac s2}A_s(R_{I^{(k)}})^{\frac12}}{\ell_k^{s+1}}\approx_s 1.$$
This proves \eqref{eq:ancestor-H-lower} with a positive constant depending only on $s$.

In particular, the preceding estimate for the argument applies when $k=n$. For $w\in R_I$, the same argument bound implies
$$\operatorname{Re}\left(\frac{1}{(1-z\overline w)^{2+s}}\right) \geq\frac{1}{2|1-z\overline w|^{2+s}}.$$
Since $\zeta_I\overline{\zeta_I}=1$ and $|1-z\overline w|\approx\ell_n$ on $R_I$, it follows that
$$\operatorname{Re}\bigl(\zeta_IU_{s,I}(z)\bigr)\gtrsim_s  \frac{\ell_n^{\frac s2}A_s(R_I)^{\frac12}} {\ell_n^{s+2}}
\approx_s \frac{1}{ \ell_n}.$$
Taking $b_s$ to be the smaller of the two positive lower-bound constants proves \eqref{eq:ancestor-H-lower} and \eqref{eq:main-U-lower} simultaneously.

\medskip
\noindent\textbf{Estimates for arcs incomparable with $I$.}\quad 
Let $J\in\mathcal F_k$, and suppose that neither $I$ nor $J$ contains the other. Let $h$ be the level of their last
common ancestor. If the indices of the two children at level $h+1$ containing $I$ and $J$ differ by $q$ in absolute
value, Lemma \ref{lem:geometry} (iii) yields, for each $z=r\xi\in E_I$,
$$\operatorname{dist}(\xi,J) \geq \frac{qL}{2}\ell_{h+1}.$$

For fixed $h$ and $q$,  the number of such arcs $J\in\mathcal F_k$ is at most $2M^{k-h-1}$. Indeed, at most
two children have indices at distance $q$ from the index of the child containing $I$, and each of those children has
$M^{k-h-1}$ descendants at level $k$.  Using
$$\ell_k=\ell_{h+1}R^{-(k-h-1)} \quad\text{and}\quad M=R^s,$$
we obtain the following bounds for the sum over the arcs with these fixed values of $h$ and $q$,
\begin{align}
\sum |H_{s,J}(z)| &\leq \frac{C_sM^{k-h-1}\ell_k^{s+1}} {(qL\ell_{h+1})^{s+1}}
= \frac{C_sR^{-(k-h-1)}}{(qL)^{s+1}},
\label{eq:prop33-branch-H}\\
\sum |U_{s,J}(z)| &\leq \frac{C_sM^{k-h-1}\ell_k^{s+1}}{(qL\ell_{h+1})^{s+2}}
=\frac{C_sR^{-2(k-h-1)}}{(qL)^{s+2}\ell_k}.
\label{eq:prop33-branch-U}
\end{align}

If $2\leq k\leq n$, every arc in $\mathcal F_k\setminus\{I^{(k)}\}$ lies in another branch. Summing \eqref{eq:prop33-branch-H} and \eqref{eq:prop33-branch-U} over $h$ and $q$, we obtain
\begin{align}
\sum_{\substack{J\in\mathcal F_k\\J\ne I^{(k)}}}
|H_{s,J}(z)| &\leq \frac{C_s}{L^{s+1}},
\label{eq:prop33-other-H}\\
\sum_{\substack{J\in\mathcal F_k\\J\ne I^{(k)}}}
|U_{s,J}(z)| &\leq \frac{C_s}{L^{s+2}\ell_k}.
\label{eq:prop33-other-U}
\end{align}
The sums over $q$ converge because $s>0$, and the geometric sums over $h$ are uniformly bounded because $R>2$.

\medskip
\noindent\textbf{Coarser levels ($2\leq k<n$).}\quad
At each such level, $I$ has a unique ancestor $I^{(k)}\in\mathcal F_k$. By \eqref{eq:ancestor-H-lower} and \eqref{eq:prop33-other-H}, the ancestor term provides a positive contribution to the real part, while the remaining terms satisfy
$$\sum_{\substack{J\in\mathcal F_k\\J\ne I^{(k)}}} |H_{s,J}(z)|\leq\frac{C_s}{L^{s+1}}.$$

For the derivative terms, \eqref{eq:UJ-bound} yields
$$|U_{s, I^{(k)}}(z)|\le\frac{C_s}{\ell_k}.$$
Combining this with \eqref{eq:prop33-other-U}, we get
$$\sum_{J\in\mathcal F_k}|U_{s,J}(z)|\leq\frac{C_s}{\ell_k}.$$
Using
$$\frac1{\ell_k}=\frac{R^{-(n-k)}}{\ell_n},$$
Lemma \ref{lem:sequence} implies
\begin{equation}\label{eq:prop33-coarse-U}
\sum_{k=2}^{n-1}a_k \sum_{J\in\mathcal F_k}|U_{s,J}(z)|
\leq\frac{C_s}{R-2}\frac{a_n}{\ell_n}, \quad n\geq3.
\end{equation}

\medskip
\noindent\textbf{The current level ($k=n$).}\quad
At level $n$, we have $I^{(n)}=I$. Thus \eqref{eq:ancestor-H-lower} provides the main contribution to $F_s$, and \eqref{eq:prop33-other-H} controls the remaining $H_{s,J}$-terms.

For the derivative, \eqref{eq:main-U-lower} provides the main contribution, while \eqref{eq:prop33-other-U} yields
\begin{equation}\label{eq:prop33-same-U}
\sum_{\substack{J\in\mathcal F_n\\J\ne I}}|U_{s,J}(z)|
\le\frac{C_s}{L^{s+2}\ell_n}.
\end{equation}

\medskip
\noindent\textbf{Finer levels ($k>n$): descendants and other branches.}\quad
Let $z\in E_I$.  Then it follows from $1-r\geq\frac7{16}\ell_n$ that \eqref{eq:HJ-bound} and \eqref{eq:UJ-bound} yield
\begin{align*}
\sum_{\substack{J\in\mathcal F_k\\J\subset I}}|H_{s,J}(z)| &\leq C_s\frac{M^{k-n}\ell_k^{s+1}}{\ell_n^{s+1}}
=C_sR^{-(k-n)},\\
\sum_{\substack{J\in\mathcal F_k\\J\subset I}}|U_{s,J}(z)|
&\leq C_s\frac{M^{k-n}\ell_k^{s+1}}{\ell_n^{s+2}}= \frac{C_s}{\ell_n}R^{-(k-n)}.
\end{align*}

Every arc in $\{J\in\mathcal F_k: J\not\subset I\}$ lies in another branch. In \eqref{eq:prop33-branch-H} and \eqref{eq:prop33-branch-U}, rewriting $k-h-1$ as $(k-n)+(n-h-1)$ and summing over $h$ and $q$, we use
$$\frac{R^{-2(k-h-1)}}{\ell_k}=\frac{R^{-(k-n)}R^{-2(n-h-1)}}{\ell_n}$$
to obtain
\begin{align*}
\sum_{\substack{J\in\mathcal F_k\\J\not\subset I}} |H_{s,J}(z)| &\leq\frac{C_sR^{-(k-n)}}{L^{s+1}}
\sum_{q=1}^\infty q^{-s-1}\sum_{h=0}^{n-1}R^{-(n-h-1)}\leq C_sR^{-(k-n)},\\
\sum_{\substack{J\in\mathcal F_k\\J\not\subset I}} |U_{s,J}(z)| &\leq\frac{C_sR^{-(k-n)}}{L^{s+2}\ell_n}
\sum_{q=1}^\infty q^{-s-2}\sum_{h=0}^{n-1}R^{-2(n-h-1)}\leq\frac{C_s}{\ell_n}R^{-(k-n)}.
\end{align*}
Combining the estimates for descendants and for arcs in other branches  yields
\begin{align*}
\sum_{J\in\mathcal F_k}|H_{s,J}(z)| &\leq C_sR^{-(k-n)},
\\
\sum_{J\in\mathcal F_k}|U_{s, J}(z)| &\leq \frac{C_s}{\ell_n}R^{-(k-n)}.
\end{align*}
By Lemma \ref{lem:sequence},
\begin{align}
\sum_{k=n+1}^\infty a_k\sum_{J\in\mathcal F_k}|H_{s,J}(z)| &\leq \frac{C_s}{R-1}a_n,
\label{eq:prop33-fine-H-tail}\\
\sum_{k=n+1}^\infty a_k\sum_{J\in\mathcal F_k}|U_{s,J}(z)| &\leq \frac{C_s}{R-1}\frac{a_n}{\ell_n}.
\label{eq:prop33-fine-U-tail}
\end{align}

\medskip
\noindent\textbf{The constant terms.}\quad
By \eqref{eq:CJ-bound}, $\#\mathcal F_k=M^k$ and $\ell_k=\ell_0R^{-k}$, we obtain
$$\sum_{J\in\mathcal F_k}|C_{s,J}|\leq C_sM^k\ell_k^{s+1}\leq C_sR^{-k}.$$
Since $\{a_k\}_{k\geq2}$ is decreasing and $R>2$, it follows that
\begin{equation}\label{eq:prop33-constant-terms}
\sum_{k=2}^{\infty}a_k\sum_{J\in\mathcal F_k}|C_{s,J}|\leq C_s\sum_{k=2}^{\infty}a_kR^{-k}\leq C_s.
\end{equation}

\medskip
\noindent\textbf{Choice of parameters and conclusion.}\quad
Fix $C_s>0$, depending only on $s$, large enough for all the upper bounds \eqref{eq:prop33-other-H}, \eqref{eq:prop33-coarse-U}, \eqref{eq:prop33-same-U}, and \eqref{eq:prop33-fine-H-tail}--\eqref{eq:prop33-constant-terms}, and enlarge it to absorb the sum of the derivative error constants. Keep the lower-bound constant $b_s$ in \eqref{eq:ancestor-H-lower} and \eqref{eq:main-U-lower} fixed. These constants are independent of $L$ and $M$.

First choose an integer $L\geq100$ such that
$$\frac{C_s}{L^{s+1}}\leq\frac{b_s}{4},\qquad
\frac{C_s}{L^{s+2}}\leq\frac{b_s}{4}.$$
With $L$ fixed, choose an integer $M\geq100$ so that \eqref{eq:LM} holds and
$$\frac{C_s}{R-2}\leq\frac{b_s}{4}.$$
This is possible because, as $M\to\infty$,
$$\frac MR=M^{1-\frac1s}\longrightarrow0,\qquad R=M^{\frac1s}\longrightarrow\infty.$$

For $2\leq k\leq n$, \eqref{eq:ancestor-H-lower} and \eqref{eq:prop33-other-H} give
\begin{align*}
\operatorname{Re}\sum_{J\in\mathcal F_k}H_{s,J}(z)
&\geq \operatorname{Re}H_{s,I^{(k)}}(z)
-\sum_{\substack{J\in\mathcal F_k\\J\ne I^{(k)}}}|H_{s,J}(z)|\\
&\geq b_s-\frac{C_s}{L^{s+1}}\\
&\geq\frac{3b_s}{4}.
\end{align*}
Multiplication by $a_k$ and summation yield
$$\operatorname{Re}\sum_{k=2}^na_k\sum_{J\in\mathcal F_k}H_{s,J}(z)\geq\frac{3b_s}{4}A_n.$$
Using \eqref{eq:atomic-series}, \eqref{eq:prop33-fine-H-tail} and \eqref{eq:prop33-constant-terms}, we conclude that
$$\operatorname{Re}F_s(z)\geq\frac{3b_s}{4}A_n-C_s-\frac{C_s}{R-1}a_n.$$
Since $A_n\to\infty$ and $a_n\to0$, there exists $n_s\geq4$ such that
$$C_s+\frac{C_s}{R-1}a_n\leq\frac{b_s}{4}A_n,\qquad n\geq n_s.$$
Consequently,
$$|F_s(z)|\geq\operatorname{Re}F_s(z)\geq\frac{b_s}{2}A_n.$$

For the derivative, \eqref{eq:prop33-coarse-U}, \eqref{eq:prop33-same-U} and \eqref{eq:prop33-fine-U-tail} imply
$$\left|\zeta_I F_s'(z)-a_n\zeta_I U_{s,I}(z)\right|
\leq C_s\left(\frac{1}{L^{s+2}}+\frac{1}{R-2}\right)\frac{a_n}{\ell_n},$$
where we have used $(R-1)^{-1}\leq(R-2)^{-1}$ and the fixed choice of $C_s$. By \eqref{eq:main-U-lower} and the choices of $L$ and $M$,
\begin{align*}
|F_s'(z)|
&\geq\operatorname{Re}\bigl(\zeta_I F_s'(z)\bigr)\\
&\geq\left[b_s-C_s\left(\frac1{L^{s+2}}+\frac1{R-2}\right)\right]\frac{a_n}{\ell_n}\\
&\geq\frac{b_s}{2}\frac{a_n}{\ell_n}.
\end{align*}
Both estimates are valid for $n\geq n_s$, $I\in\mathcal F_n$, and $z\in E_I$. Thus \eqref{eq:lower} follows with $c_s=\frac{b_s}{2}$.
\end{proof}

\subsection[Divergence and consequences]{Divergence and consequences}

Let $2\leq p<\infty$. For a level-$n$ arc $I$, the definition \eqref{eq:EI} provides an angular width and a radial height comparable to $\ell_n$, namely
\begin{equation}\label{eq:area}
A(E_I)\approx\ell_n^{2}, \quad 1-|z|^{2}\approx\ell_n,
\end{equation}
where $z\in E_I$ and $I\in\F_n$. By the lower bounds \eqref{eq:lower} and the identity $(F_s^2)'=2F_sF_s'$, the derivative of $F_s^2$ has modulus at least $2c_s^2A_n\frac{a_n}{\ell_n}$ throughout $E_I$ for $n\ge n_s$. Integrating over the pairwise disjoint regions $E_I$ and invoking \eqref{eq:area} together with \eqref{eq:mass}, we obtain
\begin{align*}
\int_{\D}|(F_s^{2})'(z)|^{p}(1-|z|^{2})^{p-2+s} dA(z)
&\geq C_{s,p}\sum_{n=n_s}^{\infty}\sum_{I\in\F_n} A_n^{p}a_n^{p}\ell_n^{-p} \ell_n^{p-2+s} \ell_n^{2}\\
&=C_{s,p}\ell_0^{s}\sum_{n=n_s}^{\infty}(A_na_n)^{p}.
\end{align*}
The lower bound \eqref{eq:Aanan} ensures that
$$\sum_{n= n_s}^\infty(A_na_n)^p\geq \Bigl(\frac34\Bigr)^{p}\sum_{n\ge\max\{n_s,4\}}\frac1{\log^{2p}(n+1)}=\infty.$$
Consequently, $F_s^2\notin\mathcal D^p_{p-2+s}$. Since $a_n$ and $L,M$ were chosen independently of $p$, the same $F_s$ serves as a counterexample for $\mathcal D^p_{p-2+s}$ across all $p\in[2,\infty)$.

\begin{proof}[Proof of Corollary~\ref{cor:conjecture}]
The symbol $\varphi(w)=w^2$ has order zero and thus satisfies the conjectured growth restriction. Theorem~\ref{thm:main} gives $S_\varphi(F_s)=F_s^2\notin\mathcal D^p_{p-2+s}$ for every $2\leq p<\infty$, which proves the corollary.
\end{proof}

This construction also strengthens the result for polynomial symbols as follows.

\begin{corollary}\label{cor:polynomial}
Let $0<s<1$. The function $F_s$ constructed in Theorem~\ref{thm:main} satisfies
$$P\circ F_s\notin\mathcal D^p_{p-2+s}$$
for every polynomial $P$ of degree at least two and every $2\leq p<\infty$.
\end{corollary}

\begin{proof}
Suppose $P$ is a polynomial of degree $d\geq2$. Since the leading coefficient of $P'$ is nonzero, there exist constants
$R_P,c_P>0$ such that
$$|P'(w)|\ge c_P|w|^{d-1}, \quad \text{whenever}~~|w|\ge R_P.$$

By \eqref{eq:lower}, there is a constant $c_s>0$ such that, for all sufficiently large $n$, every $I\in\mathcal F_n$ and every $z\in E_I$,
$$|F_s(z)|\ge c_sA_n, \quad |F_s'(z)|\ge c_s\frac{a_n}{\ell_n}.$$
Since $A_n\to\infty$ as $n\to\infty$, we may choose $N$ sufficiently large that these estimates hold, $c_sA_n\geq R_P$ and $A_n\geq1$ for all $n\geq N$. Consequently, the chain rule gives
\begin{align*}
|(P\circ F_s)'(z)| =|P'(F_s(z))|\,|F_s'(z)| \gtrsim_{s,P} A_n^{d-1}\frac{a_n}{\ell_n},
\end{align*}
whenever $n\geq N$, $I\in\mathcal F_n$ and $z\in E_I$.

Fix $2\leq p<\infty$. The regions $E_I$ are pairwise disjoint. Moreover, for $I\in\mathcal F_n$ and $z\in E_I$,
$$A(E_I)\approx \ell_n^2,\quad1-|z|^2\approx \ell_n.$$
Using these estimates and \eqref{eq:mass}, we obtain
\begin{align*}
\int_{\mathbb D}|(P\circ F_s)'(z)|^p (1-|z|^2)^{p-2+s}dA(z)
&\gtrsim_{s,p,P} \sum_{n= N}^\infty\sum_{I\in\mathcal F_n} \left(A_n^{d-1}\frac{a_n}{\ell_n}\right)^p \ell_n^{p-2+s}\ell_n^2\\
&\approx_{s,p,P} \ell_0^s\sum_{n= N}^\infty \bigl(A_n^{d-1}a_n\bigr)^p.
\end{align*}
Since $d\geq2$ and $A_n\geq1$ for $n\geq N$,
$$\sum_{n=N}^\infty \bigl(A_n^{d-1}a_n\bigr)^p\geq\sum_{n= N}^\infty (A_na_n)^p=\infty,$$
where the last equality follows from \eqref{eq:Aanan}. Therefore
$$P\circ F_s\notin\mathcal D_{p-2+s}^p.$$
The function $F_s$ is independent of both $P$ and $p$, so the conclusion holds for every polynomial $P$ of degree at least two and every $2\leq p<\infty$.
\end{proof}

\vskip 8mm
\section{Proof of Theorem~\ref{thm:entire}}
\label{sec:entire}

\begin{proof}
We first prove \textup{(iii)} $\Rightarrow$ \textup{(i)}. Suppose $\varphi(w)=aw+b$ for some $a,b\in\mathbb C$. Since $\Q_s\subset(\mathcal D_s^2\cap\mathcal B)$, we have
$$\int_{\mathbb D}|f'(z)|^2(1-|z|^2)^s dA(z) \lesssim \|f\|_{\Q_s}^2$$
for all $f\in \Q_s$.
Consequently, for $p\geq 2$,
\begin{align*}
\int_{\mathbb D}|f'(z)|^p(1-|z|^2)^{p-2+s} dA(z)&\leq \|f\|_{\mathcal B}^{p-2}\int_{\mathbb D}|f'(z)|^2(1-|z|^2)^s\,dA(z)\\
& \lesssim \|f\|_{\mathcal B}^{p-2}\|f\|_{\Q_s}^2.
\end{align*}
Since $(\varphi\circ f)'=af'$, it follows that $\varphi\circ f\in\mathcal D^p_{p-2+s}$.

The implication \textup{(i)} $\Rightarrow$ \textup{(ii)} is immediate. To prove \textup{(ii)} $\Rightarrow$ \textup{(iii)}, 
let
$$\mathcal E_m=\left\{f\in\Q_{s,0}:\|\varphi\circ f\|_{\mathcal D^p_{p-2+s}}\leq m\right\}.$$
Next, we show that $\mathcal E_m$ is closed. Take a sequence $\{f_j\}$ in $\mathcal E_m$ converging to $f$ in $\Q_{s,0}$. The continuous embedding of $\Q_s$ into the Bloch space implies locally uniform convergence of $f_j$ to $f$ and of $f_j'$ to $f'$. Since $\varphi$ is entire, we have
$$\varphi\circ f_j\to\varphi\circ f\quad\text{and} \quad (\varphi\circ f_j)'\to(\varphi\circ f)'$$
locally uniformly on $\D$. The norm term at the origin converges, and Fatou's lemma bounds the derivative integral by its lower limit. Therefore
$$\|\varphi\circ f\|_{\mathcal D^p_{p-2+s}}^p\leq\liminf_{j\to\infty}\|\varphi\circ f_j\|_{\mathcal D^p_{p-2+s}}^p
\leq m^p.$$
This proves that the limit $f$ belongs to $\mathcal E_m$.

Note that,
$$\Q_{s,0}=\bigcup_{m\geq1}\mathcal E_m.$$
Since $\Q_{s,0}$ is a Banach space, the Baire category theorem shows that $\mathcal E_{M_0}$ has non-empty interior in $\Q_{s,0}$ for some integer $M_0\geq1$. Thus, there exist a function $f_0\in \Q_{s,0}$ and $r>0$ such that
$$B_{\Q_s}(f_0,r)\cap \Q_{s,0}\subset\mathcal E_{M_0}.$$
By the density of polynomials in $\Q_{s,0}$, we can choose a polynomial $P$ satisfying
$$\|P-f_0\|_{\Q_s}<\frac r2.$$
Consequently,
$$\left(B_{\Q_s}\left(P,\frac r2\right)\cap \Q_{s,0}\right)\subset\mathcal E_{M_0}.$$

Let $F_s\in \Q_{s,0}$ be the function constructed in the proof of Theorem \ref{thm:main}, so that $F_s(0)=0$ and
$$F_s^2\notin\mathcal D^p_{p-2+s}.$$
Choose $\delta,\varepsilon>0$ sufficiently small such that
$$\delta+\varepsilon\|F_s\|_{\Q_s}<\frac r2.$$
It follows that
$$P+t+\lambda F_s\in\mathcal E_{M_0}$$
whenever $|t|<\delta$ and $|\lambda|\leq\varepsilon$. Hence
\begin{equation}\label{eq:theorem13-local-bound}
\|\varphi(P+t+\lambda F_s)\|_{\mathcal D^p_{p-2+s}}\leq M_0, \quad |t|<\delta, |\lambda|\leq\varepsilon.
\end{equation}

For $|t|<\delta$, define
$$H_t(z)=\frac1{2\pi\varepsilon^2}\int_0^{2\pi}\varphi\bigl(P(z)+t+\varepsilon e^{i\theta}F_s(z)\bigr) e^{-2i\theta} d\theta.$$
By \eqref{eq:theorem13-local-bound} and Minkowski's integral inequality, $H_t\in\mathcal D^p_{p-2+s}$. Moreover, 
$$ \|H_t\|_{\mathcal D^p_{p-2+s}}\leq M_0\varepsilon^{-2},\quad |t|<\delta.$$
To compute $H_t(z)$, fix $z\in\mathbb D$ and $|t|<\delta$. Since $\varphi$ is entire, the function
$$\lambda\longmapsto\varphi\bigl(P(z)+t+\lambda F_s(z)\bigr)$$
is entire in $\lambda$. By Cauchy's coefficient formula, $H_t(z)$ is the coefficient of $\lambda^2$ in its Taylor expansion at $\lambda=0$. Thus, 
$$H_t(z)=\frac12\varphi''(P(z)+t)F^2_s(z).$$
Therefore,
\begin{equation}\label{eq:theorem13-H-derivative}
H_t'(z)=\varphi''(P(z)+t)F_s(z)F'_s(z)+\frac12\varphi'''(P(z)+t)P'(z)F^2_s(z).
\end{equation}

Since $F_s\in\mathcal B$ and $F_s(0)=0$, 
$$|F_s(z)|\lesssim\log\frac{e}{1-|z|^2}, \quad z\in\mathbb D. $$
Because $p-2+s>-1$, we have
$$\int_{\mathbb D}|F_s(z)|^{2p} dA_{p-2+s}(z)<\infty.$$
Furthermore, $P'$ is bounded on $\overline{\mathbb D}$, and $\varphi'''$ is bounded on the compact set
$$\{P(z)+t:z\in\overline{\mathbb D},\ |t|\leq\delta\}.$$
Hence the second term in \eqref{eq:theorem13-H-derivative} is bounded in $L^p(dA_{p-2+s})$, uniformly for $|t|<\delta$. Together with the uniform bound for $\|H_t\|_{\mathcal D^p_{p-2+s}}$, this gives
\begin{equation}\label{eq:theorem13-uniform-integral}
\int_{\mathbb D}|\varphi''(P(z)+t)|^p|F_s(z)F'_s(z)|^p dA_{p-2+s}(z)\leq C,\quad |t|<\delta.
\end{equation}
Here, $C>0$ is independent of $t$.

Now suppose that $\varphi''\not\equiv0$, and define
$$J(w)=\int_{|t|<\delta}|\varphi''(w+t)|^p\,dA(t),\quad w\in\mathbb C,$$
where $dA(t)$ denotes normalized planar area measure.
By the identity theorem, each disc contains a point where $\varphi''$ is nonzero. Hence, $J(w)>0$ for all $w\in\mathbb C$. Moreover, dominated convergence implies that $J$ is continuous. Since $P(\overline{\mathbb D})$ is compact, there exists a constant $c>0$ such that
$$J(P(z))\geq c,\quad z\in\mathbb D.$$
Integrating \eqref{eq:theorem13-uniform-integral} over $|t|<\delta$ and applying Tonelli's theorem, we obtain
\begin{align*}
c\int_{\mathbb D}|F_s(z)F_s'(z)|^p dA_{p-2+s}(z)
&\leq \int_{\mathbb D}J(P(z))|F_s(z)F'_s(z)|^p dA_{p-2+s}(z)\\
&\leq C\int_{|t|<\delta}dA(t)\\
&<\infty.
\end{align*}
Since $(F_s^2)'=2F_sF_s'$, this implies $F_s^2\in\mathcal D^p_{p-2+s}$, a contradiction. Therefore $\varphi''\equiv0$, so $\varphi(w)=aw+b$ for some $a,b\in\mathbb C$.
\end{proof}

\medskip
\noindent\textbf{Data Availability.}   No data was used to support this study.

\medskip
\noindent\textbf{Conflict of interest.} The authors  declare that they have no conflicts of interest.

\medskip
\noindent\textbf{Funding.} The work was supported by the National Natural Science Foundation of China (No. 12371131 and No. 12501095), and Guangdong Polytechnic Normal University Science Foundation (No. 2026SDKYA085).

\medskip
\noindent\textbf{Use of Generative-AI tools declaration.} The authors used artificial intelligence tools for language editing, LATEX formatting, and limited assistance with individual mathematical arguments. The overall proof strategy and mathematical development are the authors’ own. All mathematical content was independently reviewed and verified by the authors, who take full responsibility for the final manuscript.


\medskip

\begin{thebibliography}{99}

\bibitem{AMV} V. \'{A}lvarez, M. M\'arquez and D. Vukoti\'c, \emph{Superposition operators between the Bloch space and Bergman spaces}, Ark. Mat., \textbf{42} (2004), 205--216.

\bibitem{BFV} S. Buckley, J. Fern\'andez  and D. Vukoti\'c, \emph{Superposition operators on Dirichlet type spaces}, Papers on Analysis, Rep. Univ. Jyv\"askyl\"a Dep. Math. Stat., vol. 83, University of Jyv\"askyl\"a, Jyv\"askyl\"a, 2001, pp. 41--61.

\bibitem{CG} G. C\'amara and J. Gim\'enez, \emph{The nonlinear superposition operator acting on Bergman spaces}, Compositio Math., \textbf{93} (1994), 23--35.

\bibitem{GGM} P. Galanopoulos, D. Girela and M. M\'arquez, \emph{Superposition operators, Hardy spaces, and Dirichlet type spaces}, J. Math. Anal. Appl., \textbf{463} (2018), 659--680.

\bibitem{HXZ} B. Hu, J. Xiao and X. Zhou, \emph{Carleson embeddings of $\Q_p$ spaces into tent spaces}, preprint, 2026, arXiv:2608.04981v2.

\bibitem{HZcomp} B. Hu and X. Zhou, \emph{A non-testing characterization of bounded and compact composition operators on $\Q_p$ spaces}, preprint, 2026, arXiv:2606.08907.

\bibitem{SW} F. Sun and H. Wulan, \emph{The nonlinear superposition operators between some analytic function spaces}, Proc. Amer. Math. Soc., \textbf{151} (2023), 3431--3437.

\bibitem{Xiao0} J. Xiao, \emph{Holomorphic $\Q$ classes}, Lecture Notes in Mathematics, vol. 1767, Springer-Verlag, Berlin, 2001.

\bibitem{Xiao} J. Xiao, \emph{Geometric $\Q_p$ Functions}, Frontiers in Mathematics, Birkh\"auser Verlag, Basel, 2006.

\bibitem{Xiong} C. Xiong, \emph{Superposition operators between $\Q_p$ spaces and Bloch-type spaces}, Complex Var. Theory Appl., \textbf{50} (2005), 935--938.

\end{thebibliography}
\end{document}